\documentclass[12pt]{article}
\usepackage{amsmath,amssymb,amsthm,color}
\usepackage[hidelinks,colorlinks=true,linkcolor=blue,citecolor=blue,urlcolor=blue,pagebackref=true]{hyperref}
\newcommand{\R}{\mathbb R}
\newcommand{\C}{\mathbb C}
\newcommand{\HH}{\mathcal H}
\newcommand{\Gk}{\Gamma_k}
\newcommand{\eps}{\varepsilon}
\newcommand{\tr}{\operatorname{tr}}
\newcommand{\supp}{\operatorname{supp}}
\newcommand{\dist}{\operatorname{dist}}
\newcommand{\dd}{\,\mathrm d}
\newcommand{\loc}{\mathrm{loc}}

\newtheorem{theorem}{Theorem}[section]
\newtheorem{proposition}[theorem]{Proposition}
\newtheorem{corollary}[theorem]{Corollary}
\newtheorem{lemma}[theorem]{Lemma}
\newtheorem{remark}[theorem]{Remark}
\numberwithin{equation}{section}

\newenvironment{aiuse}
  {\par\medskip\noindent\textbf{Use of AI tools.}\enspace\ignorespaces}
  {\par\medskip}
\title{\bfseries Interior regularity of real and complex \texorpdfstring{\(k\)}{k}-Hessian equations}
\date{}
\author{%
  Xishen Jin\thanks{%
    Department of Mathematics, Renmin University of China,
    Beijing 100872, China.
    \href{mailto:jinxishen@ruc.edu.cn}{\texttt{jinxishen@ruc.edu.cn}}.%
  }
  \and
  Jiawei Liu\thanks{%
    School of Mathematics and Statistics,
    Nanjing University of Science \& Technology,
    200 Xiaolingwei Street, Nanjing 210094, China.
    \href{mailto:jiawei.liu@njust.edu.cn}{\texttt{jiawei.liu@njust.edu.cn}}.%
  }
  \and
  Xi Zhang\thanks{%
    School of Mathematics and Statistics,
    Nanjing University of Science \& Technology,
    200 Xiaolingwei Street, Nanjing 210094, China.
    \href{mailto:mathzx@njust.edu.cn}{\texttt{mathzx@njust.edu.cn}}.%
  }
}
\begin{document}
\maketitle
\vspace{-2.2em}
\begin{abstract}
We study interior regularity for continuous admissible solutions of the real and complex \(k\)-Hessian equations. We obtain interior \(C^{2,\beta}\) regularity near a closed interior ball if and only if its radial averaging error is \(o(r^{2-2/k})\) along a sequence \(r\downarrow0\). The same criterion also characterizes local \(C^{1,1}\) regularity when \(f^{1/k}\) has a positive lower bound and its distributional Laplacian is bounded below. In particular, for smooth positive densities, we obtain interior smoothness if \(u\in C^{1,\alpha}_{\loc}\) with \(\alpha>1-2/k\). As an application, we also give estimates under a Dini condition or a critical little Hölder condition on the gradient.
\end{abstract}

\section{Introduction}

Let \(2\le k\le n\). For a real symmetric or Hermitian matrix \(X\) of size \(n\), let \(\sigma_j(X)\) be the \(j\)-th elementary symmetric function of its eigenvalues. We study the real and complex $k$-Hessian equation
\begin{equation}\label{eq:main}
\sigma_k(\HH u)=f>0
\end{equation}
on a domain \(\Omega\) in \(\R^n\) or \(\C^n\). In the real case, \(\HH u=D^2u\) is the Hessian of $u$. In the complex case, \(\HH u=(\partial_{z_i}\partial_{\bar z_j}u)_{i,j=1}^n\) is the complex Hessian of $u$. 

For \(k=n\), equation \eqref{eq:main} is the Monge--Ampère equation. For general \(k\), its elliptic branch corresponds to the Gårding cone
\[
\Gk=\{X:\sigma_j(X)>0\text{ for }1\le j\le k\}.
\]
In~\cite{CNS}, Caffarelli-Nirenberg-Spruck developed the real Dirichlet theory a class of elliptic equations depending on the eigenvalues of the real Hessian. In~\cite{TruBall}, Trudinger proved second derivative estimates on balls with \(C^{1,1}\) boundary data and \(f^{1/k}\in C^{1,1}\), allowing \(f\) to vanish. In the complex case, Li~\cite{Li} established classical solvability for the complex Dirichlet problem. For weak solutions to $k$-Hessian equations, Trudinger-Wang~\cite{TW} and Błocki~\cite{Blocki} developed the real and complex Hessian measures, respectively.

In this paper, we ask what regularity assumptions on \(u\) suffice for interior smooth regularity when the density \(f\) is smooth and positive.  
For the real $2$-Hessian equation with positive \(C^\beta\) density, Chen-Zhou-Zhu~\cite[Theorem~1.2]{CZZ} established interior \(C^{2,\beta}\) regularity for continuous admissible solutions. For Dini-continuous densities, Hung-Liu-Trudinger~\cite{HLT} gave new proofs of interior second derivative estimates for the real $2$-Hessian equation and also for strictly convex solutions of the real Monge--Ampère equation.
For \(k\ge3\), the singular solutions in Section~\ref{sec:end} have smooth positive density and grow like \(r^{2-2/k}\) in directions transverse to their singular sets.

Another motivation comes from a question of Błocki and Dinew recorded by Dinew-Guedj-Zeriahi~\cite[Question~24]{DGZ}. Consider a plurisubharmonic solution \(u\) of the complex Monge--Ampère equation on a bounded strictly pseudoconvex domain with smooth boundary.
If the density is smooth and bounded away from zero, does \(u\in C^{1,\alpha}\) for some \(\alpha>1-2/n\) imply interior smoothness? For a positive \(C^\beta\) density, \(0<\beta<1\), Dinew-Zhang-Zhang~\cite{DZZ} proved interior \(C^{2,\beta}\) regularity for \(C^{1,1}\) solutions. Li-Li-Zhang~\cite{LLZ} obtained the same regularity for \(\alpha\) close to one. Recently, Deng-Hu-Huang-Liu-Sheng-Zhang~\cite{DHHLSZ} proved the interior estimate for every \(\alpha>1-2/n\), answering the question of Błocki and Dinew for smooth densities. Under the same gradient assumption, they also proved an interior \(C^{1,1}\) estimate when \(\Delta(f^{1/n})\) is bounded below in the sense of distributions.


 Since the radial averaging preserves affine functions, so a \(C^{1,\alpha}\) solution differs from its radial average at radius \(r\) by \(O(r^{1+\alpha})\), uniformly on compact subsets.
Under the Błocki--Dinew assumption \(\alpha>1-2/n\), this error is \(o(r^{2-2/n})\).
For the general \(k\)-Hessian equation, the growth of the singular examples above suggests measuring the error relative to \(r^{2-2/k}\).
Therefore, we ask 

\begin{center}
    \emph{If the normalized error is uniformly small on an interior ball, \\does regularity follow on a smaller ball?}
\end{center}
We answer this question affirmatively in this paper. Our first theorem shows that interior regularity is equivalent to this smallness condition on every interior ball.
To state the theorem, we recall the notion of a viscosity solution and define the radial averaging operator.

We call a continuous function \(u\) admissible if every \(C^2\) function \(\phi\) touching it from above has \(\HH\phi\in\overline{\Gk}\) at the contact point. For a continuous positive function \(f\), an admissible function $u$ is a viscosity solution to $\sigma_k(\mathcal H u)=f$ if \(\sigma_k(\HH\phi)\ge f\) for any upper test $\phi$ and \(\sigma_k(\HH\phi)\le f\) for any lower test with \(\HH\phi\in\Gk\). 
For such $u$, we also denote the Hessian measure of \(u\) by \(\mu_k[u]\), with normalization \(\mu_k[u]=\sigma_k(\HH u)\dd x\) for smooth \(u\), where \(\dd x\) is Lebesgue measure on \(\R^N\) where $N=n$ in the real case and $2n$ in the complex case. For more background, see Trudinger-Wang~\cite{TW} and Błocki~\cite{Blocki}, and viscosity comparison as in Lu~\cite{Lu} in the complex case.

Let $\rho$ be a smooth radial probability density on \(\R^N\) which is positive in \(B_1\), zero outside \(B_1\), and nonincreasing in the radius. We write \(K\Subset\Omega\) when \(\overline K\) is a compact subset of \(\Omega\). For a ball \(K\Subset\Omega\) and \(0<r<\dist(K,\partial\Omega)\), we define
\begin{equation}\label{eq:excess}
 E_K(u,r)=\frac{1}{r^{\,2-2/k}}\sup_{x\in K}
       \int_{B_1}\bigl(u(x-ry)-u(x)\bigr)\rho(y)\dd y .
\end{equation}
Set \(\rho_r(y)=r^{-N}\rho(y/r)\), \(P_ru=\rho_r*u\), and \(H_ru=P_ru-u\). For \(k\)-convex functions, this radial mollification appears in
Trudinger-Wang~\cite[(2.10)]{TW}. Admissible functions are subharmonic, so \(H_ru\ge0\). For convenience, we also write
\[
\kappa=2/k,\qquad a=2-\kappa,\qquad \alpha_c=1-\kappa,
             \qquad p=k/2 .
\]
Thus \(E_K(u,r)=r^{-a}\sup_{x\in K}H_ru(x)\).

On a ball \(B\) we consider a continuous admissible solution \(u\) with density \(f\). We use either of the following hypotheses.
\begin{itemize}
\item[\textup{(H)}] We assume \(f\ge f_*>0\) and \(f\in C^\beta(B)\) for a fixed \(0<\beta<1\). We allow viscosity solutions of the real equation \(\sigma_k(D^2u)=f\) or the complex equation \(\sigma_k((\partial_{z_i}\partial_{\bar z_j}u)_{i,j=1}^n)=f\). We also allow solutions in the sense of Hessian measures, \(\mu_k[u]=f\dd x\).
\item[\textup{(R)}] We assume \(\mu_k[u]=f\dd x\), where \(f\in L^1_{\loc}(B)\), \(f^{1/k}\in L^1(B)\), and \(f^{1/k}\ge g_*>0\) almost everywhere. For some \(L\ge0\), we require \(\Delta(f^{1/k})\ge-L\) in distributions. This means that \(\int_B f^{1/k}\Delta\phi\dd x\ge-L\int_B\phi\dd x\) for every nonnegative \(\phi\in C_c^\infty(B)\). For continuous densities we may also use the viscosity equation.
\end{itemize}

\begin{theorem}\label{thm:main}
Let \(u\) be a continuous admissible solution in \(B_2\). Assume \textup{(H)} on every relatively compact ball in \(B_2\). Then
\begin{equation}\label{eq:fixedball}
 u\in C^{2,\beta}\text{ near }\overline B_1
 \quad\Longleftrightarrow\quad
 \liminf_{r\downarrow0}E_{B_s}(u,r)=0
      \quad\text{for some }1<s<2 .
\end{equation}
Here $C^{2,\beta}$ near \(\overline B_1\) means that \(u\in C^{2,\beta}(B_t)\) for some \(1<t<2\). In particular, on the whole open ball we have
\begin{equation}\label{eq:ballcriterion}
 u\in C^{2,\beta}_{\loc}(B_2)
 \quad\Longleftrightarrow\quad
 \liminf_{r\downarrow0}E_{B_t}(u,r)=0
      \quad\text{for every }0<t<2 .
\end{equation}
Under \textup{(R)} both equivalences also hold with \(C^{2,\beta}\) replaced by \(C^{1,1}\).
\end{theorem}

\begin{theorem}\label{thm:interior}
Let \(\mathcal U\) be a nonempty family of continuous admissible solutions \((u,f)\) in \(\Omega\) with common bounds on each ball \(K\Subset\Omega\). Suppose that
\begin{equation}\label{eq:interiorcriterion}
 \liminf_{r\downarrow0}\sup_{(u,f)\in\mathcal U}E_K(u,r)=0
       \qquad\text{for every ball }K\Subset\Omega .
\end{equation}
Then for each open set \(\Omega'\Subset\Omega\) there is a constant \(C_{\Omega'}\) such that every \((u,f)\in\mathcal U\) satisfies
\[
 \|u\|_{C^{2,\beta}(\Omega')}\le C_{\Omega'}\quad\text{under \textup{(H)}},\qquad
 \|u\|_{C^{1,1}(\Omega')}\le C_{\Omega'}\quad\text{under \textup{(R)}}.
\]
The same constant \(C_{\Omega'}\) works for every \((u,f)\in\mathcal U\) with common bounds.
\end{theorem}

\begin{remark}
We explain dependence of the constant $C_{\Omega'}$ in this remark. Choose \(b>0\) and \(z_1,\ldots,z_J\in\overline{\Omega'}\) such that
\[
    \overline{\Omega'}\subset\bigcup_{j=1}^J B_{b/2}(z_j),
    \qquad D_j:=B_{2b}(z_j)\Subset\Omega
    \quad (1\le j\le J).
\]
Let \(M\) be a common upper bound for
\(\|u\|_{L^\infty(D_j)}\) over all \(j\) and all \((u,f)\in\mathcal U\).
On these balls we take the common density bounds
\[
\begin{aligned}
\textup{(H)}\quad&
    f\ge f_*>0,\qquad
    \|f\|_{C^\beta(D_j)}\le F_\beta,\\
\textup{(R)}\quad&
    f^{1/k}\ge g_*>0 \ \text{a.e.},\qquad
    \|f^{1/k}\|_{L^1(D_j)}\le G_1,\qquad
    \Delta(f^{1/k})\ge -L .
\end{aligned}
\]
The Laplacian bound is understood in the sense of distributions.

Let \(\varepsilon_*\) and \(s_*\) be the constants in
Proposition~\ref{prop:onescale} for these common bounds after
rescaling each \(D_j\) to \(B_2\).
By \eqref{eq:interiorcriterion}, we may choose \(r_j\) so that
\[
    0<r_j\le b s_*,
    \qquad
    \sup_{(u,f)\in\mathcal U}
    E_{B_{3b/2}(z_j)}(u,r_j)
    \le b^{2/k}\varepsilon_*
    \quad (1\le j\le J).
\]
We may then take
\[
C_{\Omega'}=
\begin{cases}
\displaystyle
\max_{1\le j\le J}
C_{\mathrm H}\bigl(n,k,\rho,\beta,b,M,f_*^{-1},F_\beta,r_j/b\bigr)
    & \text{under \textup{(H)}},\\[5pt]
\displaystyle
\max_{1\le j\le J}
C_{\mathrm R}\bigl(n,k,\rho,b,M,g_*^{-1},G_1,L,r_j/b\bigr)
    & \text{under \textup{(R)}}.
\end{cases}
\]
\end{remark}

For the real equation with positive \(C^\beta\) density, Lyu~\cite[Theorem~1.2 and Corollary~1.4]{Lyu} obtained the interior \(C^{2,\beta}\) estimate under either of two assumptions. The first is \(u\in C^{1,\alpha}_{\loc}\) for some \(\alpha>\alpha_c\). The second is \(u\in W^{2,k(k-1)/2}_{\loc}\).
In Corollary~\ref{cor:little}, we show that Lyu's \(C^{1,\alpha}_{\loc}\) assumption is a special case of our condition on the modulus of continuity of \(Du\).

For \(k\ge3\), the averaging criterion includes the supercritical Hölder hypothesis in the real estimate. Indeed, let \(K\Subset K'\Subset\Omega\) be balls. For \(0<r<\dist(K,\partial K')\), cancellation of the affine part gives
\begin{equation}\label{eq:holderaverage}
 E_K(u,r)\le [Du]_{C^\alpha(K')}\,r^{\alpha-(1-2/k)}.
\end{equation}
Thus a common gradient bound with \(\alpha>1-2/k\) gives \eqref{eq:interiorcriterion}. In particular, we solve the following Błocki-Dinew question for $k$-Hessian equations which recovers the answer of Deng, Hu, Huang, Liu, Sheng and Zhang~\cite[Corollary~1.1]{DHHLSZ} for $k=n$.

\begin{corollary}[The Błocki--Dinew question for \(k\)-Hessian equations]\label{cor:dgz}
For $k\geq 3$, let \(u\) be a continuous admissible solution of the real or complex \(k\)-Hessian equation in \(\Omega\), with smooth positive density \(f\). If \(u\in C^{1,\alpha}_{\loc}(\Omega)\) for some \(1-2/k<\alpha\le1\), then \(u\in C^\infty(\Omega)\). For the complex \(2\)-Hessian equation, we also obtain \(u\in C^\infty(\Omega)\)
whenever \(u\in C^1_{\loc}(\Omega)\). The same conclusion holds whenever \(\liminf_{r\downarrow0}E_K(u,r)=0\) for every ball \(K\Subset\Omega\).
\end{corollary}

In Section~\ref{sec:end}, we show that the threshold \(\alpha>1-2/k\) is sharp for \(k\ge3\).
For both the real and complex equations, we give \(C^{1,1-2/k}\) solutions with smooth positive densities and unbounded Hessians.
For the real \(2\)-Hessian equation, Chen, Zhou and Zhu~\cite[Theorem~1.2]{CZZ} proved that every continuous admissible viscosity solution with positive \(C^\beta\) density is locally \(C^{2,\beta}\). For the complex \(2\)-Hessian equation, the locally Lipschitz example in Section~\ref{sec:end} has constant positive density and fails to be differentiable at the origin.


At last, we give two conditions on the gradient that imply the averaging
criterion. We assume that each solution in the family belongs to
\(C^1_{\loc}(\Omega)\). On each ball \(K\Subset\Omega\), we use the same
\(L^\infty(K)\) bound for all solutions and the same bounds in
\textup{(H)} or \textup{(R)} for all densities.

Let \(\omega\) be a modulus of continuity on \(K\) such that every
solution \(u\) in the family satisfies
\[
  |Du(x)-Du(y)|\le \omega(|x-y|),\qquad x,y\in K.
\]
In Corollary~\ref{cor:dini}, we impose a Dini-type condition on \(\omega\).
In Corollary~\ref{cor:little}, we assume the critical little Hölder
condition \(\omega(r)=o(r^{1-2/k})\) as \(r\downarrow0\).

\begin{corollary}[A Dini condition on the gradient]\label{cor:dini}
Suppose that on each ball \(K\Subset\Omega\) the gradient modulus satisfies
\begin{equation}\label{eq:dini}
 \int_0^{1/4}\left(\frac{\omega(t)}{t^{\,1-2/k}}\right)^{k/2}\frac{\dd t}{t}
 =\int_0^{1/4}\left(\frac{\omega(t)}{t}\right)^{k/2}\dd t<\infty .
\end{equation}
Then on every \(\Omega'\Subset\Omega\) we have a uniform \(C^{2,\beta}(\Omega')\) estimate under \textup{(H)} and a uniform \(C^{1,1}(\Omega')\) estimate under \textup{(R)}. For \(k=2\), \eqref{eq:dini} is the usual Dini condition on \(Du\).
\end{corollary}

\begin{corollary}[The critical little Hölder condition]\label{cor:little}
Suppose that on each ball \(K\Subset\Omega\) we have
\begin{equation}\label{eq:little}
 \eta(r):=\sup_{0<t\le r}\frac{\omega(t)}{t^{\,1-2/k}}\longrightarrow0
       \quad(r\downarrow0).
\end{equation}
Then the same interior \(C^{2,\beta}\) and \(C^{1,1}\) estimates hold under \textup{(H)} and \textup{(R)}, respectively.
\end{corollary}

In particular, \eqref{eq:little} holds for \(\omega(t)=Mt^\alpha\) with \(1-2/k<\alpha\le1\), and for
\begin{equation}\label{eq:log}
        \omega(t)=M t^{\,1-2/k}(\log(e/t))^{-\gamma},
        \qquad M>0,\quad\gamma>0,\quad 0<t\le1/4.
\end{equation}
Only when \(\gamma>2/k\), the logarithmic modulus satisfies \eqref{eq:dini}.

The paper is organized as follow. In Section~\ref{sec:tools}, we recall the properties of the Hessian cone
and derive local estimates for radial averages. In Section~\ref{sec:holder},
we show that smallness of the averaging error at one radius yields an
interior \(C^{2,\beta}\) estimate for positive \(C^\beta\) densities.
In Section~\ref{sec:rough}, we prove the interior \(C^{1,1}\) estimate
under \textup{(R)} and complete the proofs of Theorems~\ref{thm:main}
and~\ref{thm:interior}. 
Finally, in Section~\ref{sec:end}, we prove Corollarys~\ref{cor:dgz}-\ref{cor:little}. Our real and complex examples show that the exponent
\(1-2/k\) is sharp for \(k\ge3\). For the complex \(2\)-Hessian equation,
we give a singular Lipschitz solution with constant positive density.

\begin{aiuse}
We formulated the problem, identified its motivation, and developed the
initial proof strategy without AI assistance. We used OpenAI's ChatGPT
to check steps in the proofs, find related
work, and suggest improvements to the exposition. We take full
responsibility for the mathematical arguments, the references, and the
final text.
\end{aiuse}

\section{The Hessian cone and local regularization}\label{sec:tools}

We set \(P=\sigma_k\) and \(F=P^{1/k}\) on \(\Gk\). For matrices we use the Frobenius norm \(|X|=(\tr X^*X)^{1/2}\) and write \(Y\succeq_k X\) if \(Y-X\in\overline{\Gk}\). The trace functional \(\ell\) is chosen so that \(\ell(\HH v)=\Delta v\). Thus \(\ell(X)=\tr X\) on real symmetric matrices and \(\ell(X)=4\tr X\) on Hermitian matrices. We also set \(I_0=\HH(|x|^2)\), so \(I_0=2I\) in the real case and \(I_0=I\) in the complex case. We use \(c,C\) for positive constants whose values may change.

\subsection{Relative eigenvalues and supporting planes}
The cone \(\Gk\) is convex, and its closure contains the positive semidefinite matrices. On this cone \(F\) is positive, concave and homogeneous of degree one. Thus \(F(X+Y)\ge F(X)+F(Y)\). Writing \(DF(X)[Y]\) for the derivative of \(F\) at \(X\) in the direction \(Y\), we obtain from concavity and Euler's identity
\begin{equation}\label{eq:support}
 D F(X)[Y]\ge F(Y),\qquad D F(X)[X]=F(X),\qquad
 F(Y)=\inf_{X\in\Gk}D F(X)[Y]\quad(Y\in\Gk).
\end{equation}
The representation by supporting planes also holds for \(Y\in\overline{\Gk}\). Indeed, we may take \(X=Y+sI\) and use \(DF(X)[Y]\le F(Y+sI)\) as \(s\downarrow0\). For \(X,Y\in\Gk\) we define the eigenvalues \(\lambda_1,\ldots,\lambda_k\) of \(Y\) relative to \(X\) by
\[
          P(Y+tX)=P(X)\prod_{i=1}^k(t+\lambda_i).
\]
By Gårding's theorem in the form given by Harvey-Lawson~\cite{HL}, the relative eigenvalues are positive. Moreover, \(Y\succeq_k sX\) if and only if each \(\lambda_i\ge s\). Comparing the constant terms and then the coefficients of \(t^{k-1}\), we obtain
\begin{equation}\label{eq:roots}
 \prod_{i=1}^k\lambda_i=\frac{P(Y)}{P(X)},\qquad
 \sum_{i=1}^k\lambda_i=\frac{k D F(X)[Y]}{F(X)} .
\end{equation}
We shall use the following two consequences of \eqref{eq:roots}.

\begin{lemma}\label{lem:relative}
(i) Let \(V,Z\in\Gk\) satisfy \(F(Z)=1\), \(F(V)\ge c_0>0\), and \(DF(Z)[V]\le C_0\). Then \(cZ\preceq_k V\preceq_k CZ\), where \(c,C\) depend only on \(k,c_0,C_0\).

(ii) Let \(X,Y\in\Gk\) satisfy \(F(X)=F(Y)=g_0\) with \(0<c_0\le g_0\le C_0\). If \(DF(X)[Y]\le g_0+e\) and \(e\ge0\) is sufficiently small, then
\[
                    \ell(X)\le (1+C\sqrt e)\ell(Y).
\]
\end{lemma}
\begin{proof}
For (i) we take \(Z\) as the base matrix in \eqref{eq:roots}. The sum of the relative eigenvalues is at most \(kC_0\) and their product is at least \(c_0^k\). Each eigenvalue therefore lies between \(c_0^k/(kC_0)^{k-1}\) and \(kC_0\). Applying the cone criterion to \(V-cZ\) and \(CZ-V\) gives (i).

For (ii) we take \(X\) as the base matrix. The relative eigenvalues now have product one, so \(\sum_i\log\lambda_i=0\). By \eqref{eq:roots},
\[
 0\le\sum_i(\lambda_i-1-\log\lambda_i)
       =\sum_i\lambda_i-k\le ke/g_0 .
\]
By (i), applied to \(X/g_0\) and \(Y/g_0\), all the \(\lambda_i\) lie in a fixed compact subinterval of \((0,\infty)\) for small \(e\). On this interval \(s-1-\log s\ge c(s-1)^2\). Hence \(\lambda_i\ge1-C\sqrt e\) for every \(i\), and \(Y\succeq_k(1-C\sqrt e)X\). Taking traces gives (ii) after decreasing the upper bound on \(e\).
\end{proof}

We next bound the coefficients of the linearized equation in terms of the trace. Let \(\Pi\) be the linear map such that \(\Pi D^2v=\HH v\). In real coordinates we define the symmetric matrix \(a_X\) by \(a_X:M=DF(X)[\Pi M]\), where \(A:M=\tr(AM)\) for symmetric matrices. In the real case \(\Pi\) is the identity. If \(c_0\le F(X)\le C_0\) and \(\ell(X)\le m\) for some \(m\ge1\), then
\begin{equation}\label{eq:ell}
             \frac{c}{m}I\le a_X\le C m^{k-1}I .
\end{equation}
To prove this, we first note that \(|X|^2=(\tr X)^2-2\sigma_2(X)\le(\tr X)^2\), since \(k\ge2\). In an eigenbasis of \(X\), write \(P_i\) for the derivative of \(P\) in the \(i\)-th eigenvalue. If we decrease that eigenvalue by \(t\), the polynomial becomes \(P(X)-tP_i\). The trace is zero at \(t=\tr X\), so the ray reaches \(\partial\Gk\) at some \(t_0\le\tr X\). There \(P=0\), which yields \(P_i=P(X)/t_0\ge P(X)/\tr X\). On the other hand, \(P_i\le C|X|^{k-1}\) by its degree. Since the eigenvalues of \(DF(X)\) are \(F(X)P_i/(kP(X))\), we obtain \eqref{eq:ell}. In the complex case the corresponding real matrix \(a_X\) has each of these eigenvalues twice, with a factor of \(1/4\).

\subsection{Linear inequalities for weak solutions}
We first pass from the nonlinear equation to linear inequalities. Under either hypothesis of Theorem~\ref{thm:main}, every fixed \(B\in\Gk\) gives
\begin{equation}\label{eq:weak}
                     D F(B)[\HH u]\ge g \quad\text{in distributions},
                     \qquad g=f^{1/k}.
\end{equation}
For a viscosity solution, \eqref{eq:support} gives the inequality at every upper contact. The operator \(DF(B)[\HH\,\cdot\,]\) is linear, elliptic and has constant coefficients. Thus the equivalence proved by Ishii~\cite{Ishii} gives \eqref{eq:weak} in distributions. Applying the same result to the trace, we see that every admissible \(u\) is subharmonic. In particular, \(\Delta u\) is a positive measure.

For a Hessian-measure solution under either hypothesis, let \(\mathcal S\) be the symmetric \(k\)-linear form with \(\mathcal S(B,\ldots,B)=P(B)\). We first work in \(\C^n\). In the local mixed Hessian inequality of Dinew and Lu~\cite[Theorem~3.9]{DL}, we take \(u\) and \(k-1\) copies of a quadratic function with complex Hessian \(B\). With Lebesgue measure as the reference measure, this gives
\[
  \mathcal S(\HH u,B,\ldots,B)\ge g\,P(B)^{1-1/k}\dd x .
\]
Indeed, the inequality allows a reference measure that vanishes on \(k\)-polar sets. Each such set is locally contained in the \(-\infty\) set of a \(k\)-subharmonic function finite somewhere, so it has Lebesgue measure zero. Finally, \(DP(B)[Y]=k\mathcal S(Y,B,\ldots,B)\). Multiplying the last inequality by \(P(B)^{1/k-1}\) therefore gives \eqref{eq:weak}.

For the real equation, we extend \(u\) to a local product by \(U(x+iy)=u(x)\). For smooth \(u\), the identity \(\HH U=D^2u/4\) gives \(\mu_k[U]=4^{-k}\mu_k[u]\otimes\dd y\). Mollification and weak continuity give the same identity for the given \(u\). We can therefore apply the complex inequality with base matrix \(B/4\) and density root \(g/4\). Since \(DF(B/4)=DF(B)\), integration in \(y\) against a nonnegative test function of integral one yields \eqref{eq:weak} in the real case.

For continuous \(g\), \eqref{eq:weak} and the linear equivalence in Ishii~\cite{Ishii} give \(DF(B)[\HH\phi]\ge g\) at each upper test \(\phi\). Taking the infimum over \(B\) gives the upper viscosity inequality. To treat lower tests under \textup{(R)}, we first specify the representative of \(g\). Since \(\Delta g\ge-L\), the function \(g+L|x|^2/(2N)\) has a subharmonic representative. We use this representative and subtract the quadratic to define \(g\) pointwise. Its ball averages converge to its value at the center, so \(g\ge g_*\) everywhere. The submean inequality on balls of fixed radius then gives
\begin{equation}\label{eq:gbound}
              g_*\le g(x)\le G:=C_N(\|g\|_{L^1(B_2)}+L)
              \qquad (x\in B_{7/4}).
\end{equation}
For either a continuous density or this representative, let \(\phi\) touch \(u\) from below at \(x\), with \(\HH\phi(x)\in\Gk\). If \(F(\HH\phi(x))>g(x)\), upper semicontinuity of \(g\) gives the same strict inequality on a small closed ball about \(x\). It persists there after we replace \(\phi\) by \(\phi-\eps|\cdot-x|^2\) for small \(\eps>0\). Adding a constant \(0<c<\eps r^2\), where \(r\) is the radius, puts the new test below \(u\) on the boundary and above \(u\) at \(x\). This contradicts the comparison principle in~\cite{TW,Blocki}. Hence \(F(\HH\phi(x))\le g(x)\), just as for continuous viscosity data.

\subsection{Mollification on finitely many scales}
We use the averages \(P_s\) from \eqref{eq:excess}. Spherical means of a subharmonic function increase with the radius. Their radial average therefore gives
\[
                  0\le H_su\le H_tu\qquad(0<s\le t).
\]
Convolving \eqref{eq:weak} and taking the infimum in \eqref{eq:support}, we obtain \(F(\HH P_su)\ge P_sg\). In particular, \(\HH P_su\in\Gk\), since positive averages preserve \(\overline{\Gk}\) and \(P_sg\ge g_*>0\). If \(Du\) has modulus \(\omega\) on the ball of convolution, then
\begin{equation}\label{eq:ordinary}
      0\le H_su\le s\omega(s),\qquad |D^2P_su|\le C\omega(s)/s .
\end{equation}
The first estimate follows by subtracting the tangent plane. For the second, we differentiate the convolution of \(Du\) and use \(\int D\rho_s=0\). Under \textup{(H)} we use \(g=f^{1/k}\), \(g_*=f_*^{1/k}\) and \(|P_sg-g|\le Cs^\beta\). Under \textup{(R)}, the submean inequality for \(g+L|x|^2/(2N)\) gives \(P_sg\ge g-CLs^2\).

We work on \(B_2\). For each \(0<t<1/8\) and each \(u\), set \(s_j=2^{-j}t\). By local uniform convergence \(P_su\to u\), we can fix a finite integer \(J\ge0\) such that
\begin{equation}\label{eq:tail}
                 \sup_{B_{7/4}} H_{s_{J+1}}u\le t^2 .
\end{equation}
We use the same \(J\) at every center for this \(u,t\). With \(Z_J=\sum_{j=0}^J4^{-j}\), put
\[
 A_tu=Z_J^{-1}\sum_{j=0}^J4^{-j}P_{s_j}u,\qquad
 Q_t=A_tu-u,\qquad X_t=\HH A_tu.
\]
The estimates below are uniform in \(J\). This allows the depth of the sum to depend on the solution.

\begin{lemma}\label{lem:moll}
Let \(\mu=\Delta u\). On \(B_{7/4}\) we have
\begin{align}
 &\tfrac34 H_tu\le Q_t\le H_tu,\qquad
       c t^{2-N}\mu(B_{t/4}(x))\le H_tu(x),\label{eq:massdefect}\\
 &c t^{2-N}\mu(B_{t/4}(x))\le Q_t(x)
             \le C t^2\Delta A_tu(x)+t^2 .\label{eq:defect}
\end{align}
Also \(F(X_t)\ge g_*\) and \(F(X_t)\ge g-e(t)\), where \(e(t)=Ct^\beta\) under \textup{(H)} and \(e(t)=CLt^2\) under \textup{(R)}. If \(Du\) has modulus \(\omega\) on \(B_t(x)\), then at \(x\)
\begin{equation}\label{eq:crude}
            |X_t|+|\HH P_tu|\le C\omega(t)/t,\qquad Q_t\le t\omega(t).
\end{equation}
\end{lemma}
\begin{proof}
The coefficient of \(P_tu\) is \(1/Z_J\ge3/4\). Since \(0\le H_{s_j}u\le H_tu\), we obtain \(\tfrac34 H_tu\le Q_t\le H_tu\). Concavity gives the lower bounds for \(F(X_t)\). When \(Du\) has a modulus, we sum \eqref{eq:ordinary} and use \(\sum_{j\ge0}4^{-j}2^j=2\).

For the mass estimates, write \(\rho(x)=\widehat\rho(|x|)\). On \(B_1\) set \(\psi(x)=\int_{|x|}^1 b\widehat\rho(b)\dd b\), and extend it by zero. Then \(0\le\psi\le C\rho\) and \(\partial_s\rho_s=s\Delta\psi_s\), where \(\psi_s(x)=s^{-N}\psi(x/s)\). Thus
\[
       P_su-P_{s/2}u=\int_{s/2}^s b\,(\psi_b*\mu)\dd b
                       \le Cs^2\Delta P_su .
\]
Here \(\rho_b\le 2^N\rho_s\) for \(s/2\le b\le s\). Since \(\psi\) has a positive minimum on \(\overline B_{1/2}\), the same integral at \(s=t\) is at least \(ct^{2-N}\mu(B_{t/4}(x))\). This proves both lower bounds. A related estimate for the ordinary average appears in Lyu~\cite[eqs.~(2.3)--(2.4)]{Lyu}.

To prove the upper bound in \eqref{eq:defect}, telescope each \(H_{s_j}u\) down to \(s_{J+1}\). The coefficient of \(P_{s_i}u-P_{s_{i+1}}u\) is \(Z_J^{-1}\sum_{j=0}^i4^{-j}\le1\). Hence the sum of these differences is bounded by \(C\sum_{i=0}^Js_i^2\Delta P_{s_i}u=CZ_Jt^2\Delta A_tu\). The common remainder is at most \(t^2\) by \eqref{eq:tail}.
\end{proof}

\subsection{A trace estimate on a ball}
We shall solve several auxiliary Dirichlet problems on balls. For smooth boundary data and a smooth positive right-hand side, the classical results of Caffarelli-Nirenberg-Spruck~\cite{CNS} and Li~\cite{Li} give smooth admissible solutions up to the boundary.

\begin{lemma}\label{lem:balltrace}
Let \(b,\varphi\in C^\infty(\overline B_1)\) with \(b>0\). Let \(v\) be the admissible solution of \(F(\HH v)=b\) in \(B_1\) with \(v=\varphi\) on \(\partial B_1\). Put \(K=\|b\|_{C^{1,1}(\overline B_1)}+\|\varphi\|_{C^{1,1}(\overline B_1)}\). For \(0<d<1\) we have
\begin{equation}\label{eq:balltrace}
             0\le\Delta v(x)\le \frac{C_{n,k} K}{1-d^2}\qquad(x\in B_d).
\end{equation}
\end{lemma}
\begin{proof}
For the real equation we apply the Hessian estimate of Trudinger~\cite[Theorem~1 and (18)]{TruBall}. For the complex equation we estimate the trace along complex tangential directions. Given a smooth function \(w\), write \(w_{i\bar j}=\partial_{z_i}\partial_{\bar z_j}w\) and set
\[
       \mathcal T w=\sum_{i,j=1}^n(\delta_{ij}-z_i\bar z_j)w_{i\bar j}.
\]
On the unit sphere this is the trace over the complex tangent space. In the ball, write \(H=\HH v\). Since \(k\ge2\), we have \(|H|^2=(\tr H)^2-2\sigma_2(H)\le(\tr H)^2\). The largest eigenvalue of \(H\) is therefore at most \(\tr H\). It follows that \(\mathcal T v\ge(1-|z|^2)\tr H=(1-|z|^2)\Delta v/4\).

Let \(L\psi=DF(H)[\HH\psi]\). For each fixed unit complex direction \(\xi\), we differentiate the equation twice in the real directions \(\xi\) and \(i\xi\). Concavity gives \(Lv_{\xi\bar\xi}\ge b_{\xi\bar\xi}\). Since the matrix \((\delta_{ij}-z_i\bar z_j)\) is positive semidefinite on the ball, the product rule yields
\[
        L(\mathcal T v)\ge \mathcal T b
                    -2\operatorname{Re}\sum_i z_i\partial_{z_i}b-b .
\]
Indeed, when one derivative falls on \(z_i\bar z_j\), we commute the remaining derivatives of \(v\) and use \(L(\partial_{z_i}v)=\partial_{z_i}b\) and its conjugate. When both fall on \(z_i\bar z_j\), the sum contributes \(-DF(H)[H]=-b\).

It remains to bound \(\mathcal T v\) on the sphere. Put \(\rho=|z|^2-1\). For \(A=CK\) sufficiently large, \(\varphi+A\rho\) is an admissible subsolution and \(\varphi-A\rho\) is superharmonic. Comparison gives \(|v-\varphi|\le A|\rho|\). Since \(v=\varphi\) on the sphere, we may write \(v-\varphi=q\rho\) near it, with \(q\) smooth and \(|q|\le A\). The first tangential derivatives of \(\rho\) vanish on the sphere, and \(\HH\rho=I\). Hence \(\mathcal T v=\mathcal T\varphi+(n-1)q\le CK\) there.

In the ball the preceding differential inequality gives \(L(\mathcal T v)\ge-CK\). Also \(L\rho=DF(H)[I]\ge F(I)>0\) by \eqref{eq:support}. We can therefore apply the maximum principle to \(\mathcal T v+CK\rho\), with \(C\) chosen large enough. This gives an upper bound \(CK\) for that function and hence, after increasing \(C\), for \(\mathcal T v\) on \(B_1\). The lower bound \(\mathcal T v\ge(1-|z|^2)\Delta v/4\) proves \eqref{eq:balltrace}.
\end{proof}

\section{The one-scale estimate and Hölder densities}\label{sec:holder}
We first work on \(B_2\) and assume smallness on \(B_{7/4}\) at one radius. We obtain a gradient exponent above \(\alpha_c\) under either density hypothesis. For Hölder densities we then prove the interior trace bound on concentric balls. At the end of Section~\ref{sec:rough} we use these bounds to prove the criterion on \(B_2\).

\subsection{A comparison at two scales}
We adapt the lower test of Deng-Hu-Huang-Liu-Sheng-Zhang~\cite[Propositions~3.1 and~4.1]{DHHLSZ} to two independent radii. We keep the Hessian bound at the larger radius in the estimate. We first observe that if \(Y\in\Gk\), \(F(Y)\ge g_*\) and \(|Y|\le W\) with \(W\ge1\), then
\begin{equation}\label{eq:margin}
           Y-d_W I_0\in\Gk,\qquad d_W=cW^{1-k}.
\end{equation}
Indeed, \(P(Y)\ge g_*^k\). Along the segment from \(Y\) to \(Y-d_W I_0\), the change in the degree-\(k\) polynomial \(P\) is at most \(C d_W W^{k-1}\). We choose \(c\) so that this is less than \(g_*^k\). Since \(P=0\) on \(\partial\Gk\), the segment stays in \(\Gk\). Lyu~\cite[Lemma~3.1]{Lyu} uses this polynomial estimate in the real case to construct a barrier for the homogeneous equation.

\begin{lemma}\label{lem:gain}
Fix \(\theta=1/4\) and \(C_1>0\). There are constants \(C,D\) depending only on \(n,k,C_1\), the fixed mollifier and the bounds \(0<g_*\le g\le G\), with the following property. Take \(0<t<h\le1/8\) such that \(h^2e(t)\le C_1t^2\), where \(e(t)\) is given by Lemma~\ref{lem:moll}. For \(W\ge1\), set \(r=DhW^p\). Suppose \(\overline B_r(x)\subset B_{7/4}\) and that on this ball
\[
   |\HH P_hu|\le W,\qquad 0\le P_hu-u\le h^2W,\qquad 0\le Q_t\le h^2W .
\]
Then
\begin{equation}\label{eq:gainstep}
       Q_t(x)\le\theta\sup_{\overline B_r(x)}Q_t+Ct^2W .
\end{equation}
\end{lemma}
\begin{proof}
Set \(M=\sup_{\overline B_r(x)}Q_t\). If \(M\le t^2W\), the conclusion follows at once. Otherwise put \(A=\theta M/(h^2W)\). The hypotheses give \(A\le\theta\), \(A(P_hu-u)\le\theta M\), and \(e(t)/A\le C_1/\theta\). Moreover, \(r^2=D^2h^2W^k\) and \(A d_W=c\theta M/(h^2W^k)\). We can therefore fix \(D\) so that \(2M/r^2\le A d_W/2\).

On \(\overline B_r(x)\) we maximize
\[
                Q_t+A(P_hu-u)-2M|\,\cdot-x|^2/r^2 .
\]
The value at \(x\) is nonnegative, whereas on the boundary the expression is at most \(-(1-\theta)M\). Let \(M_*\) be its maximum and \(\xi\) an interior point where it is attained. Then \((A_tu+AP_hu-2M|\,\cdot-x|^2/r^2-M_*)/(1+A)\) touches \(u\) from below at \(\xi\). Write \(X=X_t(\xi)\) and \(Y=\HH P_hu(\xi)\). By \eqref{eq:margin} and the choice of \(D\), the test Hessian \(Z=(X+AY-2M I_0/r^2)/(1+A)\) lies in \(\Gk\). Hence \(F(Z)\le g(\xi)\).

Let \(B[V]=DF(Z)[V]\). By the supporting-plane inequality, \(B[X]\ge F(X)\ge g(\xi)-e(t)\). Also \(B[Y]\ge d_WB[I_0]\) by \eqref{eq:margin}. Substituting these inequalities into \((1+A)B[Z]=B[X]+AB[Y]-2MB[I_0]/r^2\) gives
\[
   B[X]+\tfrac12 A B[Y]\le(1+A)g(\xi).
\]
It follows that \(B[X]\le(1+A)g(\xi)\) and \(B[Y]\le2g(\xi)+2e(t)/A\le C\). Since \(F(X),F(Y)\ge g_*\), we may apply Lemma~\ref{lem:relative}(i) to each matrix with base \(Z/F(Z)\). Thus \(\ell(X)\le C\ell(Y)\le CW\). Since \(W\ge1\), \eqref{eq:defect} gives \(Q_t(\xi)\le Ct^2W\). Comparing the values at \(x\) and \(\xi\) gives \(Q_t(x)\le M_*\le Q_t(\xi)+\theta M\), as required.
\end{proof}

\subsection{From one radius to all smaller radii}
We first record how a bound \(H_tu\le Kt^{2-d}\) gives gradient regularity, where \(0<d<1\). Suppose the bound holds on an interior ball for every \(t\le t_0\). By \eqref{eq:massdefect},
\[
      \mu(B_s(x))\le CKs^{N-d}\qquad(4s\le t_0),\qquad \mu=\Delta u .
\]
On a smaller ball the same inequality holds up to a fixed radius after increasing the constant. Indeed, testing \(\mu\) against a cutoff bounds its mass there in terms of \(\|u\|_\infty\). Let \(\chi\) be a smooth cutoff equal to one on a still smaller ball, and let \(V=\Phi*(\chi\mu)\), where \(\Delta\Phi\) is the unit point mass at zero. Away from zero, \(|D\Phi(z)|\le C|z|^{1-N}\) and \(|D^2\Phi(z)|\le C|z|^{-N}\), also for \(N=2\). For \(b=|x-y|\), sum over annuli of radii \(2^{-i}b\) near either point and \(2^ib\) outside \(B_{2b}(x)\). In the latter region we subtract the two gradient kernels. These estimates give
\[
       |DV(x)-DV(y)|
       \le C\sum_{i\ge0}(2^{-i}b)^{1-d}
             +Cb\sum_{i\ge0}(2^ib)^{-d}\le C_d b^{1-d}.
\]
The same mass bound controls \(V\) and \(DV\) locally. Since \(u-V\) is harmonic where \(\chi=1\), the interior harmonic estimates give a local \(C^{1,1-d}\) bound for \(u\). This argument also applies to a bound on \(Q_t\), by \eqref{eq:massdefect}.

\begin{proposition}\label{prop:critical}
Let \(u\) be a bounded continuous admissible solution on \(B_2\) under \textup{(H)} or \textup{(R)}. There are \(m_*>0\), \(s_0>0\) and \(0<d<\kappa\) with the following property. Suppose that \(0<S_0\le s_0\) and
\begin{equation}\label{eq:normalized}
             H_{S_0}u(x)\le m_* S_0^a\qquad(x\in B_{7/4}).
\end{equation}
Then
\begin{equation}\label{eq:powergain}
                  \|u\|_{C^{1,1-d}(B_{27/16})}\le K .
\end{equation}
The numbers \(m_*,s_0,d\) depend only on \(n,k,\rho\) and the data. The constant \(K\) may also depend on \(S_0\).
\end{proposition}
\begin{proof}
Suppose first that \(H_Su\le m S^a\) on \(B_R\), where \(R\le7/4\), \(S^\kappa\le m\le1\) and \(S\le1/64\). Set \(h=S/4\) and \(t=S/q\), where \(q>4\) will be fixed below. By \eqref{eq:massdefect} and the trace bound on \(\Gk\),
\begin{equation}\label{eq:feedback}
 |\HH P_hu(x)|\le C\Delta P_hu(x)
    \le C h^{-N}\mu(B_h(x))
    \le C h^{-N}S^{N-2}H_Su(x)\le C m h^{-\kappa}.
\end{equation}
Moreover, \(H_hu,Q_t\le H_Su\le 4^a m h^a\) on \(B_R\). Thus \(W=C_0mh^{-\kappa}\) satisfies all three size assumptions of Lemma~\ref{lem:gain} and \(W\ge1\), for a fixed \(C_0\). As \(\kappa p=1\), the radius in that lemma is
\[
                        \ell=DhW^p=C_3m^p .
\]

Take \(C_1=1\) in Lemma~\ref{lem:gain}. For now assume that \((q/4)^2 e(t)\le1\). We apply \eqref{eq:gainstep} \(b\) times at the same \(t,h\). At each step we allow the center of the supremum to move by at most \(\ell\). Hence, whenever \(b\ell<R\),
\[
    \sup_{B_{R-b\ell}}Q_t
       \le \theta^b\sup_{B_R}Q_t+
                       \frac{C}{1-\theta}t^2 W .
\]
The estimates \(Q_t\le H_Su\) on the outer ball and \(H_tu\le4Q_t/3\) on the inner ball now give
\begin{equation}\label{eq:block}
   t^{-a}\sup_{B_{R-b\ell}}H_tu
    \le \frac43\left(\theta^b q^a+
                 \frac{CC_0}{1-\theta}(4/q)^\kappa\right)m .
\end{equation}
We first take \(q\) large enough that \(q^\kappa>2\) and the second term, including \(4/3\), is at most \(1/4\). With this \(q\) fixed, we take an integer \(b\) so that \((4/3)\theta^b q^a\le1/4\). The right-hand side of \eqref{eq:block} is then at most \(m/2\).

Choose \(0<m_*\le1\) so that \(bC_3m_*^p/(1-2^{-p})\le1/64\). Next take \(0<s_0\le1/64\) so that \(s_0^\kappa\le m_*\) and \((q/4)^2e(t)\le1\) for all \(t\le s_0\). These choices use only the stated data. Starting with \eqref{eq:normalized}, put
\[
       S_j=q^{-j}S_0,\qquad m_j=2^{-j}m_*,
       \qquad R_0=7/4,\qquad R_{j+1}=R_j-bC_3m_j^p .
\]
Since \(q^\kappa>2\), we have \(S_j^\kappa\le m_j\) at every step. The total loss in radius is at most \(1/64\). Induction using \eqref{eq:block} gives \(H_{S_j}u\le m_jS_j^a\) on \(B_{R_j}\) for every \(j\), and all these balls contain \(B_{55/32}\).

Finally, let \(\sigma=\log 2/\log q\). If \(S_{j+1}<s\le S_j\), monotonicity of \(H_su\) gives on \(B_{55/32}\)
\[
        H_su\le H_{S_j}u\le m_* S_0^{-\sigma}S_j^{a+\sigma}
                       \le 2q^a m_*S_0^{-\sigma}s^{a+\sigma}.
\]
Thus the initial bound at \(S_0\) gives a bound at every smaller radius. With \(d=\kappa-\sigma\) we have \(0<d<\kappa\le1\) and \(a+\sigma=2-d\). The potential estimate above proves \eqref{eq:powergain}.
\end{proof}

\subsection{Improving the power for a Hölder density}
Now assume (H). By Proposition~\ref{prop:critical}, \(Du\) has modulus \(K s^{1-d}\) on an interior ball, with \(d<\kappa\). We choose \(\tau=1-\beta/2\) and \(h_0=t^\tau\), so \(h_0^2e(t)\le Ct^{2\tau+\beta}=Ct^2\). For \(t<h\le h_0\), \eqref{eq:ordinary} and \eqref{eq:crude} give the bounds in Lemma~\ref{lem:gain} with \(W(h)=C(1+K)h^{-d}\) on a smaller ball. We take \(t\) sufficiently small throughout. Set \(h_j=2^{-j}h_0\) and let \(J\) be the first index with \(h_J\le t\). Since \(pd<1\), the radii \(r_j=Dh_jW(h_j)^p\) satisfy
\begin{equation}\label{eq:radii}
       \sum_{j\ge0}r_j\le C\sum_{j\ge0}h_j^{1-pd}
                 =\frac{C h_0^{1-pd}}{1-2^{-(1-pd)}} .
\end{equation}
The right-hand side tends to zero with \(t\), so the balls needed for the comparison stay inside the original ball. We now iterate \eqref{eq:gainstep}, enlarging the ball for the supremum by \(r_j\) at step \(j\). At the last step we use \(t^{-2}Q_t\le Kt^{-d}\). We obtain
\[
      t^{-2}Q_t\le C\sum_{j<J}\theta^j h_j^{-d}+K\theta^Jt^{-d}
                       \le C h_0^{-d}=Ct^{-\tau d}.
\]
The last inequality follows from \(t\ge h_J\) and \(\theta 2^d<1\). The same potential estimate now gives \(u\in C^{1,1-\tau d}\) on a smaller ball. Each repetition multiplies \(d\) by \(\tau<1\). After finitely many steps on nested balls between \(B_{27/16}\) and \(B_{3/2}\) we obtain \(u\in C^{1,1-\delta}(B_{3/2})\) with
\begin{equation}\label{eq:small}
                     0<\delta<\beta/(8k).
\end{equation}

\subsection{Trace estimates on concentric balls}
Li-Li-Zhang~\cite[eq.~(1.3)]{LLZ} freeze the density at the center of a ball and smooth the boundary values for the complex Monge--Ampère equation. We use this Dirichlet problem for \(F\). Comparing the solutions at radii \(s\) and \(2s\) will give a uniform bound for their traces.

\begin{proposition}\label{prop:freeze}
Assume \textup{(H)} and let \(u\in C^{1,1-\delta}(B_{3/2})\), where \(\delta\) satisfies \eqref{eq:small}. Then \(0\le\Delta u\le C\) in distributions on \(B_{9/8}\).
\end{proposition}
\begin{proof}
Fix \(x_*\in B_{9/8}(0)\) and write \(g_0=g(x_*)\). Within this proof \(B_s\) denotes \(B_s(x_*)\). We take \(0<r_*<1/16\), to be fixed below. For \(0<s\le2r_*\), let \(v_s\) solve
\[
       F(\HH v_s)=g_0\ \text{in }B_s,\qquad v_s=P_{s^2}u\ \text{on }\partial B_s .
\]
For these solutions we claim
\begin{equation}\label{eq:freezeerror}
 \|v_s-u\|_{L^\infty(B_s)}\le Cs^{2+\beta},\qquad
 0\le\Delta v_s\le Cs^{-2\delta}\quad\text{on }B_{3s/4}.
\end{equation}
On \(\partial B_s\), \eqref{eq:ordinary} gives \(|v_s-u|\le Cs^{4-2\delta}\), while \(|g-g_0|\le Cs^\beta\) throughout \(B_s\). Put \(q=c_1s^\beta(|\,\cdot-x_*|^2-s^2)\). By superadditivity, adding \(q\) increases the value of \(F\) by at least \(c_1s^\beta F(I_0)\). For \(c_1\) large, comparison gives \(u+q\le v_s\) and \(v_s+q-Cs^{4-2\delta}\le u\). Since \(4-2\delta>2+\beta\), this proves the first bound.

For the trace bound, let \(\ell_*\) be the affine tangent to \(u\) at \(x_*\). We apply \eqref{eq:balltrace} to \(s^{-2}(v_s-\ell_*)(x_*+s\,\cdot)\). Its right-hand side is \(g_0\). The rescaled boundary extension and its first derivatives are bounded by \(Cs^{-\delta}\), since \(Du\) has modulus \(Ct^{1-\delta}\). Its second derivatives are bounded by \(C(s^2)^{-\delta}\) by \eqref{eq:ordinary}. Taking \(d=3/4\) gives \eqref{eq:freezeerror}.

Set \(w_s=\Delta v_s\), \(T(s)=\sup_{B_{s/2}}w_s\), and \(L_s\phi=DF(\HH v_s)[\HH\phi]\). Differentiating \(F(\HH v_s)=g_0\) twice in each real coordinate and summing, we get \(L_sw_s\ge0\) by concavity. For \(s\le r_*\), \(x\in B_{s/2}\), and \(A=s^{-2-\beta/2}\), we maximize
\[
       w_s+A(v_{2s}-v_s)-K s^{-2-2\delta}|\,\cdot-x|^2
          \quad\text{on }\overline B_{s/4}(x).
\]
By \eqref{eq:freezeerror} we have \(|A(v_{2s}-v_s)|\le Cs^{\beta/2}\) and \(0\le w_s\le Cs^{-2\delta}\) on this ball. The quadratic term on its boundary equals \(-Ks^{-2\delta}/16\), so a fixed large \(K\) places the maximum at an interior point \(\xi\). With \(X=\HH v_s(\xi)\) and \(Y=\HH v_{2s}(\xi)\), we apply \(L_s\) at \(\xi\) to obtain
\[
 0\le D F(X)[Y]-g_0
       \le K A^{-1}s^{-2-2\delta}D F(X)[I_0]
       \le C s^{\beta/2-2k\delta}.
\]
Here the lower bound follows from \eqref{eq:support} and \(F(X)=F(Y)=g_0\). For the upper bound we used \eqref{eq:ell} with \(m=1+Cs^{-2\delta}\). By \eqref{eq:small}, the exponent \(\gamma_0=\beta/2-2k\delta\) is positive. For small \(s\), Lemma~\ref{lem:relative}(ii) therefore gives
\[
           w_s(\xi)\le(1+Cs^{\gamma_0/2})w_{2s}(\xi).
\]
The values of \(A(v_{2s}-v_s)\) at \(x\) and \(\xi\) differ by at most \(Cs^{\beta/2}\). Comparing the two points and using \(\xi\in B_{3s/4}\subset B_{(2s)/2}\), we obtain
\begin{equation}\label{eq:frozeniteration}
          T(s)\le(1+Cs^{\gamma_0/2})T(2s)+Cs^{\beta/2}.
\end{equation}
We take \(r_*\) small enough for Lemma~\ref{lem:relative}(ii) to apply whenever \(s<r_*\). We iterate \eqref{eq:frozeniteration} up to the first radius \(2^js\in[r_*,2r_*)\). The product of the factors \(1+C(2^is)^{\gamma_0/2}\) is bounded, since their logarithms sum to at most \(C\sum_{i<j}(2^is)^{\gamma_0/2}\le Cr_*^{\gamma_0/2}\). The additive errors also form a bounded geometric sum. Finally, \eqref{eq:freezeerror} bounds \(T(2^js)\), so \(T(s)\le C\) uniformly in \(s\) and \(x_*\).

To pass this bound to \(u\), take \(0\le\zeta\le1\) smooth with support in \(B_{s/2}\), equal to one on \(B_{s/4}\), and \(|D^2\zeta|\le Cs^{-2}\). Integration by parts and \eqref{eq:freezeerror} give
\[
 \mu(B_{s/4})\le\int \zeta w_s\dd x
                +\int(u-v_s)\Delta\zeta\dd x
            \le C s^N+C s^{N+\beta}.
\]
Since this bound holds at every center and every sufficiently small radius, the covering theorem for balls gives \(\mu\le C\dd x\) on \(B_{9/8}(0)\).
\end{proof}

\subsection{The \texorpdfstring{\(C^{2,\beta}\)}{C²,β} estimate}\label{sec:schauder}
The interior Poisson estimate gives \(u\in W^{2,q}_{\loc}(B_{9/8})\) for every \(1<q<\infty\). Fix \(q>N\) and an \(L^q\) Lebesgue point \(x\) of \(D^2u\). By the scaled Morrey inequality, \(Du\) differs from its affine part by \(o(r)\) uniformly on \(B_{r/2}(x)\). Integration gives a second-order Taylor polynomial for \(u\) with error \(o(r^2)\). Adding \(\eps|\,\cdot-x|^2\) gives an upper test. As \(\eps\downarrow0\), we get \(\HH u(x)\in\overline{\Gk}\) and \(P(\HH u(x))\ge f(x)>0\), so \(\HH u(x)\in\Gk\). Subtracting the same quadratic now gives an admissible lower test. We conclude that \(P(\HH u)=f\) almost everywhere.

The inequalities \(|\HH u|\le\tr\HH u\le C\) and \(F(\HH u)\ge f_*^{1/k}\) place the essential range of \(\HH u\) in a compact subset of \(\Gk\). Since \(F\) is concave, the closed convex hull \(K\) of this range also lies in \(\Gk\). On the space of real symmetric matrices we set
\[
                 \widehat F(M)=\inf_{X\in K}D F(X)[\Pi M].
\]
By \eqref{eq:ell} and \eqref{eq:support}, \(\widehat F\) is concave and uniformly elliptic. If \(\Pi M\in K\), taking \(X=\Pi M\) also gives \(\widehat F(M)=F(\Pi M)\). Thus \(\widehat F(D^2u)=g\) almost everywhere. Since \(u\in W^{2,q}_{\loc}\) for \(q>N\), it solves the equation in the viscosity sense. The interior theory of Caffarelli-Cabré~\cite{CC} then gives \(u\in C^{2,\alpha_0}_{\loc}\) for some \(\alpha_0>0\).

By continuity, \(\HH u\in K\) everywhere. Since \(F\) is smooth near \(K\), \(\Pi\) is constant and \(g\in C^\beta\), the nonlinear Schauder estimate of Chu~\cite[Theorem~2.2]{Chu} gives \(u\in C^{2,\beta}(B_1)\). In odd real dimension we extend \(u\) constantly in one extra variable and add the pure second derivative in that variable to the operator. The extended equation satisfies the same hypotheses in even dimension. This gives the normalized \(C^{2,\beta}(B_1)\) bound under \textup{(H)} and \eqref{eq:normalized}.

\section{A lower bound for the Laplacian of the density root}\label{sec:rough}

Assume \textup{(R)} and the initial bound \eqref{eq:normalized}. Put \(g=f^{1/k}\). By Proposition~\ref{prop:critical}, \(Du\) has modulus \(K s^{1-d}\) on \(B_{27/16}\), where \(0<d<2/k\). We use the same exponent \(d\) throughout this section. On the ball \(D=B_{13/8}\) we regularize both \(g\) and the boundary values. For \(0<\eps<1/32\), set \(g_\eps=P_\eps g\) and let \(v_\eps\) solve
\[
             F(\HH v_\eps)=g_\eps\quad\text{in }D,\qquad
             v_\eps=P_\eps u\quad\text{on }\partial D .
\]
Convolution and the submean inequality give \(g_*\le g_\eps\le G\), \(g_\eps\ge g-CL\eps^2\), and \(\Delta g_\eps\ge-L\). By \eqref{eq:ordinary}, \(P_\eps u\) is an admissible subsolution with the same boundary values as \(v_\eps\). Hence \(u\le P_\eps u\le v_\eps\). For the reverse bound we add \(cL\eps^2(|x|^2-(13/8)^2)\) to \(v_\eps\). By superadditivity this raises the value of \(F\) to at least \(g\) if \(c\) is large enough. On \(\partial D\) the resulting function exceeds \(u\) by at most \(K\eps^{2-d}\). Subtracting this constant and applying comparison, we obtain
\begin{equation}\label{eq:roughapprox}
       0\le v_\eps-u\le e_\eps:=K\eps^{2-d}+CL\eps^2 .
\end{equation}
Here we use comparison for Hessian measures, or viscosity comparison when the density is continuous and \(u\) is a viscosity solution. By \eqref{eq:gbound}, differentiating the convolution gives \(\|g_\eps\|_{C^{1,1}(\overline D)}\le C\eps^{-2}\). For \(P_\eps u\) the same bound follows by differentiating the kernel and using \(\|u\|_{L^\infty(B_2)}\). Rescaling Lemma~\ref{lem:balltrace} to \(D\), we find
\begin{equation}\label{eq:terminal}
        0\le\Delta v_\eps\le C_u\eps^{-2}\qquad\text{on }B_{3/2}.
\end{equation}
We use this bound at the last scale of the iteration.

\subsection{A linearized estimate for the trace}
Fix \(\eps\) and write \(v=v_\eps\), \(w=\Delta v\), and \(L_v\phi=DF(\HH v)[\HH\phi]\). Twice differentiating \(F(\HH v)=g_\eps\) in the \(i\)-th real direction gives \(L_vv_{ii}+D^2F(\HH v)[\HH v_i,\HH v_i]=\partial_{ii}g_\eps\). The second term is nonpositive by concavity. Summing in \(i\), we obtain
\begin{equation}\label{eq:traceineq}
             L_v w\ge\Delta g_\eps\ge-L .
\end{equation}
For \(\eps\le h<1/32\), set \(S=P_hu-v+e_\eps\). Choose \(K_1\ge1\) and put \(W(h)=K_1h^{-d}\). By \eqref{eq:ordinary}, \eqref{eq:powergain} and \eqref{eq:roughapprox} we may choose \(K_1\) depending on \(n,K,L\) so that
\[
             |\HH P_hu|\le W(h),\qquad 0\le S\le h^2W(h)
                 \qquad\text{on }B_{3/2}.
\]
Here we used \(\eps^{2-d}\le h^{2-d}\). Fix \(0<\theta<1/4\) and set \(r=D_0hW(h)^p\), where we choose \(D_0\) below. If \(\overline B_r(x)\subset B_{3/2}\) and \(M=\sup_{\overline B_r(x)}w\), we claim that
\begin{equation}\label{eq:roughstep}
                 w(x)\le\theta M+C_\theta W(h).
\end{equation}
We may suppose \(M>W(h)\). With \(A=\theta M/(h^2W(h))\), consider
\[
                w+A S-2M|\,\cdot-x|^2/r^2
\]
on \(\overline B_r(x)\). Because \(0\le AS\le\theta M\), the maximum occurs at an interior point \(\xi\). Put \(X=\HH v(\xi)\), \(Y=\HH P_hu(\xi)\). With \(d_h=cW(h)^{1-k}\), \eqref{eq:margin} gives \(DF(X)[Y]\ge d_hDF(X)[I_0]\). As in Lemma~\ref{lem:gain}, we choose \(D_0\) so that \(2M/r^2\le Ad_h/2\). Applying \(L_v\) at \(\xi\) and using \eqref{eq:traceineq}, we find
\[
  0\ge-L+A\bigl(\tfrac12 D F(X)[Y]-g_\eps(\xi)\bigr).
\]
Since \(M>W(h)\), we have \(A\ge\theta h^{-2}\). It follows that \(DF(X)[Y]\le 2g_\eps(\xi)+2L/A\le C_\theta\). Lemma~\ref{lem:relative}(i), with base matrix \(X/F(X)\), gives \(\ell(X)\le C_\theta\ell(Y)\) because \(F(Y)\ge g_*\) and \(F(X)\le G\). Hence \(w(\xi)\le C_\theta W(h)\). Comparing the values at \(x\) and \(\xi\), and using \(AS\le\theta M\), proves \eqref{eq:roughstep}.

Since \(pd<1\), we can choose \(h_0<1/32\) so small that \(D_0K_1^p h_0^{1-pd}/(1-2^{-(1-pd)})<1/8\). For \(\eps<h_0\) put \(h_j=2^{-j}h_0\) and \(J=\lfloor\log_2(h_0/\eps)\rfloor\). Starting from \(B_{9/8}\), we apply \eqref{eq:roughstep} for \(j=0,\ldots,J\), increasing the radius by \(D_0h_jW(h_j)^p\) at each step. All these balls lie in \(B_{3/2}\). Since \(W(h_j)=2^{jd}W(h_0)\) and \(d<1\), the bound \eqref{eq:terminal} at the last scale gives
\[
 \sup_{B_{9/8}}w
 \le C_\theta W(h_0)\sum_{j=0}^J(2\theta)^j
                      +C_u\theta^{J+1}\eps^{-2}.
\]
Since \(2^{-J-1}h_0<\eps\), the last term is at most \(C_u h_0^{-2}(4\theta)^{J+1}\). This tends to zero as \(\eps\downarrow0\), while the first term is bounded independently of \(C_u\). By \eqref{eq:roughapprox}, \(v_\eps\to u\) locally uniformly. Testing against nonnegative smooth functions and passing to the limit therefore yields the asserted bound for \(\Delta u\). In the real case \(|D^2v_\eps|\le\tr D^2v_\eps\). The same passage to the limit bounds every second derivative of \(u\) and gives \(u\in C^{1,1}(B_1)\).

\subsection{The real Hessian in the complex case}
In the complex case we have so far bounded \(\HH v_\eps\). To control all real second derivatives we use the equation for \(w=\Delta v_\eps\) in divergence form. With \(N=2n\ge4\), \(U=B_{9/8}\), and \(v=v_\eps\), define the real symmetric matrix \(A(x)\) by
\[
           A(x):D^2\phi=D P(\HH v(x))[\HH\phi].
\]
At \(\HH v\) we have \(DP=k g_\eps^{k-1}DF\). The trace estimate and \eqref{eq:ell} therefore give \(\lambda I\le A\le\Lambda I\) on \(U\) with ellipticity constants \(0<\lambda\le\Lambda\) independent of \(\eps\). Moreover, the Newton tensor \(DP(\HH v)\) is divergence free. Indeed, in the derivative of a minor, interchanging two row indices reverses the sign and leaves the two holomorphic derivatives unchanged. The terms thus cancel in pairs. The same argument with column indices applies to the antiholomorphic derivatives. In real coordinates this gives \(\sum_i\partial_i A_{ij}=0\) for every \(j\). Consequently \(A:D^2w=\operatorname{div}(A\nabla w)\), and \eqref{eq:traceineq} yields the positive measure
\begin{equation}\label{eq:posmeasure}
           \dd\mu_\eps=\bigl(\operatorname{div}(A\nabla w)+C_2\bigr)\dd x\ge0,\qquad
           C_2=kG^{k-1}L .
\end{equation}
We shall bound the Newtonian potential of a localization of this measure uniformly in \(\eps\).

Choose concentric balls \(B_1\Subset U_0\Subset U_1\Subset U_2\Subset U_3\Subset U\). Take a smooth cutoff \(0\le\chi\le1\) supported in \(U_3\) and equal to one on \(U_2\). To estimate \(\mu_\eps(U_3)\), choose a nonnegative smooth cutoff \(\zeta\) supported in \(U\) and equal to one on \(U_3\). Since \(A\) is symmetric and divergence free, two integrations by parts give
\[
          \int\zeta\dd\mu_\eps=\int w\, A:D^2\zeta\dd x+C_2\int\zeta\dd x .
\]
The right-hand side is bounded independently of \(\eps\). We extend \(A\) by a constant symmetric matrix outside \(U\), preserving the ellipticity bounds. Let \(G_A(y,z)\) be the positive fundamental solution of \(-\operatorname{div}(A\nabla)\) on \(\R^N\), with pole at \(z\). For this scalar operator we use the bounds in~\cite{LSW,HK} and the interior Hölder estimate away from the pole. Writing \(d=|x-z|>0\), we have
\begin{align}
 c|y-z|^{2-N}\le G_A(y,z)&\le C|y-z|^{2-N},\notag\\
 |G_A(y,z)-G_A(x,z)|&\le C (|y-x|/d)^\alpha d^{2-N}
                    \quad (|y-x|<d/2)                         \label{eq:kernel}
\end{align}
for some \(\alpha\in(0,1)\) depending only on \(N,\lambda,\Lambda\). For a finite signed measure \(\nu\) we write \(G_A\nu(y)=\int G_A(y,z)\dd\nu(z)\) whenever this integral exists.

Put \(P_0=G_A(\chi\mu_\eps)\). The support of \(\chi\) has positive distance from \(\partial U\), and \(\mu_\eps(U_3)\le C\). The first bound in \eqref{eq:kernel} thus gives \(P_0\le C\) on \(\partial U\). Inside \(U\), \eqref{eq:posmeasure} gives, in the sense of distributions,
\[
          -\operatorname{div}(A\nabla(w+P_0))=C_2\dd x-(1-\chi)\mu_\eps\le C_2\dd x .
\]
We compare \(w+P_0\) with \(K+c((9/8)^2-|x|^2)\). We choose \(K\) to bound the boundary values and \(c\) so that \(2c\tr A\ge C_2\) on \(U\). Since \(w\ge0\), this gives \(0\le P_0\le C\) throughout \(U\). Put \(\nu=\chi(\mu_\eps-C_2\dd x)\). The lower bound for \(G_A\) now bounds the Newtonian potential of \(\chi\mu_\eps\) by \(CP_0\). Direct integration gives the same uniform bound for the potential of \(\chi\dd x\). It follows that
\begin{equation}\label{eq:mass}
           \sup_{x\in U}\int |x-z|^{2-N}\dd|\nu|(z)\le C .
\end{equation}
By \eqref{eq:kernel} and \eqref{eq:mass}, \(H=w+G_A\nu\) is bounded on \(U\). On \(U_2\) we have \(\chi=1\), so \(\operatorname{div}(A\nabla H)=0\) there. The interior Hölder estimate gives a uniform bound for \(H\) in \(C^\alpha(\overline U_1)\).

Take a smooth cutoff \(\zeta_0\) supported in \(U_1\) and equal to one on \(U_0\). Since \(\Delta v=w\), the function \(v-\Phi*(\zeta_0 w)\) is bounded and harmonic in \(U_0\). It suffices to bound \(D^2(\Phi*(\zeta_0 w))\) on \(B_1\). We write \(w=H-G_A\nu\) and apply the Poisson Schauder estimate to the term with \(\zeta_0 H\). For the remaining term let \(K_{ij}=\partial_{ij}\Phi\) off the origin. Its integral over each sphere centered at zero vanishes. We claim that for \(x\in B_1\), \(z\in\supp\chi\), \(d=|x-z|>0\), and \(a>0\),
\begin{equation}\label{eq:compose}
 \left|\int_{|x-y|>a}K_{ij}(x-y)\zeta_0(y)G_A(y,z)\dd y\right|
                  \le C d^{2-N}.
\end{equation}
Write \(s=|x-y|\). For \(a<s<d/2\), spherical cancellation allows us to subtract \(\zeta_0(x)G_A(x,z)\). By \eqref{eq:kernel} and the smoothness of \(\zeta_0\), this part is bounded by \(Cd^{2-N}\int_0^{d/2}(s/d)^\alpha\dd s/s\). For \(d/2\le s\le2d\), we bound \(|K_{ij}|\) by \(Cd^{-N}\) and integrate \(|y-z|^{2-N}\) over \(B_{3d}(z)\). Finally, for \(s>2d\) we have \(|y-z|\ge s/2\), which gives the bound \(C\int_{2d}^\infty s^{1-N}\dd s\). Each contribution is at most \(Cd^{2-N}\), independently of \(a\).

We integrate \eqref{eq:compose} against \(|\nu|\). By Fubini's theorem and \eqref{eq:mass}, the truncated convolutions of \(K_{ij}\) with \(\zeta_0 G_A\nu\) are uniformly bounded. In distributions, \(D_{ij}\Phi\) equals the principal value of \(K_{ij}\) plus a multiple of the point mass at zero. The latter contributes a bounded multiple of \(\zeta_0 G_A\nu\). We conclude that \(\sup_{B_1}|D^2v_\eps|\le C\), uniformly in \(\eps\). By \eqref{eq:roughapprox} the same bound passes to \(u\). Together with \eqref{eq:powergain}, this gives the normalized \(C^{1,1}(B_1)\) estimate under \textup{(R)}.

\subsection{The ball estimate and the interior criterion}
\begin{proposition}[An estimate at one radius]\label{prop:onescale}
Let \(u\) be a bounded continuous admissible solution in \(B_2\) under \textup{(H)} or \textup{(R)}. There are constants \(\varepsilon_*>0\) and \(0<s_*<1/4\) with the following property. If
\begin{equation}\label{eq:onescale}
 E_{B_{3/2}}(u,S)\le\varepsilon_*
        \qquad\text{for some }0<S\le s_* ,
\end{equation}
then
\[
 \|u\|_{C^{2,\beta}(B_1)}\le C\quad\text{under \textup{(H)}},\qquad
 \|u\|_{C^{1,1}(B_1)}\le C\quad\text{under \textup{(R)}}.
\]
We choose \(\varepsilon_*,s_*\) in terms of \(n,k,\rho\), an upper bound for \(\|u\|_{L^\infty(B_2)}\), and the density data. In \textup{(H)} these are \(f_*,\beta\) and an upper bound for \(\|f\|_{C^\beta(B_2)}\). In \textup{(R)} they are \(g_*,L\) and an upper bound for \(\|f^{1/k}\|_{L^1(B_2)}\). The constant \(C\) may also depend on \(S\).
\end{proposition}
\begin{proof}
Under \eqref{eq:normalized} we have proved the \(C^{2,\beta}(B_1)\) estimate in \textup{(H)} and the \(C^{1,1}(B_1)\) estimate in \textup{(R)}. We now use \eqref{eq:onescale} to obtain this normalized condition. Fix \(x_0\in B_1\), set \(\lambda=1/4\), and on \(B_2\) put
\[
               v(y)=\lambda^{-2}u(x_0+\lambda y),
               \qquad f_v(y)=f(x_0+\lambda y).
\]
Then \(v\) solves the same equation with density \(f_v\). Under \textup{(R)}, the lower bound for \(\Delta(f_v^{1/k})\) is \(-\lambda^2L\). The remaining bounds depend only on the original data and this fixed \(\lambda\). The scaling of the Hessian measure follows first for smooth functions and then by weak continuity. We use \(m_*,s_0\) from Proposition~\ref{prop:critical} for these rescaled bounds. For \(s=S/\lambda\) and \(y\in B_{7/4}\), we have \(x_0+\lambda y\in B_{3/2}\) and
\[
            s^{-a}H_s v(y)
               =\lambda^{-\kappa}S^{-a}H_Su(x_0+\lambda y).
\]
Take \(\varepsilon_*=\lambda^\kappa m_*\) and \(s_*=\lambda s_0\). Then \eqref{eq:onescale} gives \eqref{eq:normalized} for \(v\) at \(s\). Scaling back, we obtain the corresponding bound for \(u\) on \(B_\lambda(x_0)\), uniformly in \(x_0\). For \(x,y\in B_1\) with \(|x-y|<\lambda\), we use the estimate on \(B_\lambda(x)\). For \(|x-y|\ge\lambda\), the supremum bounds for the derivatives control the Hölder or Lipschitz quotient. This proves the estimate on \(B_1\).
\end{proof}

\begin{proof}[Proof of Theorem~\ref{thm:main}]
We first prove necessity. Let \(K\Subset K'\Subset B_2\) be concentric balls. Under either regularity conclusion, \(Du\) has a Lipschitz bound \(M\) on \(K'\). For \(x\in K\) and \(0<r<\dist(K,\partial K')\), we subtract the affine tangent of \(u\) at \(x\) in \eqref{eq:excess}. Since \(\int_{B_1}y\rho(y)\dd y=0\), Taylor's inequality gives
\begin{equation}\label{eq:taylorexcess}
 0\le E_K(u,r)\le \frac{M}{2}\,r^{2/k}\int_{B_1}|y|^2\rho(y)\dd y .
\end{equation}
Thus \(E_{B_t}(u,r)\to0\) for every \(0<t<2\).

For sufficiency, fix \(0<t<s<2\) and assume \(\liminf_{r\downarrow0}E_{B_s}(u,r)=0\). Set \(b=(s-t)/4\). For \(z\in\overline B_t\) we have \(B_{2b}(z)\Subset B_s\). The function \(v_z(y)=b^{-2}u(z+by)\) solves the rescaled equation on \(B_2\), with data bounded independently of \(z\). Indeed, the Hölder seminorm of \(f(z+b\,\cdot)\) is at most \(b^\beta[f]_{C^\beta(B_s)}\) in \textup{(H)}. In \textup{(R)} its root has \(L^1\) norm at most \(b^{-N}\|f^{1/k}\|_{L^1(B_s)}\) and Laplacian at least \(-b^2L\). For all sufficiently small \(r\), a change of variables gives
\begin{equation}\label{eq:scaleexcess}
 E_{B_{3/2}}(v_z,r/b)=b^{-2/k}E_{B_{3b/2}(z)}(u,r)
                       \le b^{-2/k}E_{B_s}(u,r).
\end{equation}
We choose \(\varepsilon_*,s_*\) from Proposition~\ref{prop:onescale} for the common rescaled bounds. By the assumption on \(B_s\), some \(0<r\le bs_*\) makes the right-hand side of \eqref{eq:scaleexcess} at most \(\varepsilon_*\). We apply the proposition at \(S=r/b\) and scale back. This gives the corresponding estimate on each \(B_b(z)\), uniformly in \(z\). As in the proof of the proposition, the local seminorms control pairs at distance less than \(b\), and the supremum norms control the remaining pairs. Thus we have the estimate on \(B_t\). Taking \(t<s<2\) proves \eqref{eq:ballcriterion}.

Finally, if the test holds on one \(B_s\) with \(1<s<2\), we take \(1<t<s\) and obtain regularity on \(B_t\), a neighborhood of \(\overline B_1\). Conversely, any such neighborhood contains \(\overline B_t\) for some \(1<t<2\). We apply \eqref{eq:taylorexcess} on \(B_s\) with \(1<s<t\). This proves \eqref{eq:fixedball} under either density hypothesis.
\end{proof}

\begin{proof}[Proof of Theorem~\ref{thm:interior}]
Assume \eqref{eq:interiorcriterion} and fix an open set \(\Omega'\Subset\Omega\). Choose \(b>0\) such that \(B_{2b}(z)\Subset\Omega\) for every \(z\in\overline{\Omega'}\). We cover \(\overline{\Omega'}\) by finitely many balls \(B_{b/2}(z_j)\) with centers in \(\overline{\Omega'}\). On each \(B_{2b}(z_j)\) the solution and density bounds are uniform in the family.

Fix \(j\) and put \(K_j=B_{3b/2}(z_j)\). As in \eqref{eq:scaleexcess}, the rescaled solutions on \(B_2\) have common data bounds. Choose \(\varepsilon_*,s_*\) from Proposition~\ref{prop:onescale} for these bounds. By \eqref{eq:interiorcriterion} we may choose a single \(0<r_j\le bs_*\) such that
\[
 b^{-2/k}\sup_{(u,f)\in\mathcal U}E_{K_j}(u,r_j)\le\varepsilon_* .
\]
The scaling identity in \eqref{eq:scaleexcess} now gives \eqref{eq:onescale} for every rescaled solution at \(S=r_j/b\). Applying the proposition and scaling back gives a common bound on \(B_b(z_j)\).

If \(x,y\in\Omega'\) and \(|x-y|<b/2\), we choose \(j\) with \(x\in B_{b/2}(z_j)\). Both points then lie in \(B_b(z_j)\). For \(|x-y|\ge b/2\) we use the supremum bounds for the derivatives. Thus \(C_{\Omega'}\) depends only on \(b\), the data on the finitely many balls, and the chosen radii \(r_j\).

Conversely, fix a ball \(K\Subset\Omega\) and enlarge it to a concentric ball \(K'\Subset\Omega\) with \(K\Subset K'\). The interior estimates give a common Lipschitz bound \(M\) for the gradients on \(K'\). Applying \eqref{eq:taylorexcess} to each solution and taking the supremum over \(\mathcal U\) proves \eqref{eq:interiorcriterion}.
\end{proof}

\section{Examples at the critical exponent}\label{sec:end}

In this section, we prove the last three corollaries.

\subsection{Interior smoothness and sharpness of the gradient exponent}

\begin{proof}[Proof of Corollary~\ref{cor:dgz}]
If \(u\in C^{1,\alpha}_{\loc}(\Omega)\) with \(\alpha>1-2/k\), then \eqref{eq:holderaverage} gives \(E_K(u,r)\to0\) on every ball \(K\Subset\Omega\). Hence it suffices to prove the assertion under the averaging condition. Fix \(0<\beta<1\). Since \(f\) is smooth and positive, it satisfies \textup{(H)} on each relatively compact ball. We apply Theorem~\ref{thm:interior} to \(\mathcal U=\{(u,f)\}\) and obtain \(u\in C^{2,\beta}_{\loc}(\Omega)\).

For a real unit vector \(e\) and small \(h\ne0\), write \(u_h(x)=(u(x+he)-u(x))/h\). Let \(X_s=(1-s)\HH u(x)+s\HH u(x+he)\). Subtracting the equations at \(x+he\) and \(x\) gives
\[
   \int_0^1 DF(X_s)[\HH u_h(x)]\dd s=\frac{g(x+he)-g(x)}{h}.
\]
On each smaller ball the matrices \(X_s\) stay in a compact subset of \(\Gk\). Thus the coefficients are uniformly elliptic and have uniformly bounded \(C^\beta\) norms. The right-hand side also has a uniform \(C^\beta\) bound. The interior Schauder estimate then bounds \(u_h\) in \(C^{2,\beta}\) on a smaller ball. Letting \(h\to0\) gives \(D_eu\in C^{2,\beta}_{\loc}\). Repeated differentiation and the same estimate give \(u\in C^\infty(\Omega)\).
\end{proof}

We now show that the threshold \(\alpha_c=1-2/k\) in Corollary~\ref{cor:dgz} is sharp for \(3\le k\le n\). In each case we construct a solution with smooth positive density whose gradient is \(\alpha_c\)-Hölder and whose Hessian is unbounded.

\paragraph{The real equation.}
Write \(x=(y,s,w)\in\R^{k-1}\times\R\times\R^{n-k}\), with the last factor omitted if \(k=n\). Set \(a=2-2/k\). On the set \(|y|<1\), \(|w|<1\), \(|s|<s_0<\sqrt{(a-1)/(a+1)}\), take
\[
                       u_{\rm r}(y,s,w)=(1+s^2)|y|^a.
\]
Let \(r=|y|\) and \(q(s)=(a-1)-(a+1)s^2\), which is positive for \(|s|<s_0\). For \(r>0\) the Hessian has \(k-2\) eigenvalues \(a(1+s^2)r^{a-2}\) tangent to the sphere in \(y\). In the radial and \(s\) directions we obtain the block
\[
  \begin{pmatrix}
  a(a-1)(1+s^2)r^{a-2}&2asr^{a-1}\\
  2asr^{a-1}&2r^a
  \end{pmatrix}.
\]
This block has determinant \(2aq(s)r^{2a-2}\), and the \(n-k\) eigenvalues in the \(w\) directions vanish. Multiplying by the tangential eigenvalues and using \(ak-2k+2=0\), we obtain
\[
           P(D^2u_{\rm r})=2a^{k-1}(1+s^2)^{k-2}q(s)>0 .
\]

\paragraph{The complex equation.}
Write \(z=(z_1,z',w)\in\C\times\C^{k-1}\times\C^{n-k}\), and set \(b=1-1/k\), \(R=|z'|^2\), \(T=|z_1|^2\). On the product of unit balls we take
\[
                      u_{\rm c}(z)=(1+T)R^b .
\]
In the first \(k\) variables this is the complex Pogorelov example described by Błocki-Dinew~\cite[p.~412]{BD}. At a point with \(R>0\), choose unitary coordinates so that \(z'=(\sqrt R,0,\ldots,0)\). In the \(k-2\) tangential directions the eigenvalue is \(b(1+T)R^{b-1}\). The \(z_1\) and radial complex directions give the block
\[
 \begin{pmatrix}
   R^b & b\bar z_1 R^{b-1/2}\\
   b z_1 R^{b-1/2} & b^2(1+T)R^{b-1}
 \end{pmatrix}.
\]
Its determinant is \(b^2R^{2b-1}\), since \(T=|z_1|^2\). Multiplying by the tangential eigenvalues and using \(bk-k+1=0\), we obtain
\[
                  P(\HH u_{\rm c})=b^k(1+T)^{k-2}>0 .
\]

\paragraph{The equations on the singular sets.}
We smooth the two examples by replacing \(|y|^a\) with \((r^2+\eps)^{a/2}\) and \(R^b\) with \((R+\eps)^b\). The tangential eigenvalues in the first \(k\) variables remain positive. The real and complex block determinants are now, respectively,
\[
 2a(r^2+\eps)^{a-2}\bigl((1+s^2)\eps+q(s)r^2\bigr),\qquad
 b(R+\eps)^{2b-2}\bigl((1+T)\eps+bR\bigr).
\]
Each block has a positive diagonal entry and positive determinant. The real approximations are therefore convex and the complex ones plurisubharmonic. After multiplication by the tangential eigenvalues, their \(k\)-Hessian densities are
\[
  2a^{k-1}(1+s^2)^{k-2}
      \frac{(1+s^2)\eps+q(s)r^2}{r^2+\eps},\qquad
  b^{k-1}(1+T)^{k-2}
      \frac{(1+T)\eps+bR}{R+\eps}.
\]
On each compact set these densities are uniformly bounded and converge almost everywhere to the densities computed above. At the same time the functions converge locally uniformly. Thus dominated convergence and weak continuity of Hessian measures give the measure equations on the whole domain, including the singular subspaces.

We also check the viscosity inequalities there. On the singular subspace the function and its gradient vanish. Along a transverse ray through such a point the function grows as a positive multiple of \(|t|^{2-2/k}\). Since \(2-2/k<2\), there is no \(C^2\) upper test. For a lower test, the Hessian is nonpositive on the singular subspace. In the complex case this follows by restriction to each complex line in the subspace. The subspace has dimension \(n-k+1\) over the relevant field, so the positive eigenspace of the test Hessian \(X\) has dimension at most \(k-1\). Its positive part \(X_+\), obtained by replacing the negative eigenvalues by zero, therefore satisfies \(P(X_+)=0\). If \(X\in\Gk\), monotonicity gives \(0<P(X)\le P(X_+)\), a contradiction.

Finally, in both examples the transverse derivative is a smooth factor times \(|y|^{\alpha_c-1}y\), with \(y\) denoting the real coordinates of \(z'\) in the complex case. This map is \(\alpha_c\)-Hölder. Indeed, for two points at distance \(h\), its size is \(O(h^{\alpha_c})\) if both are within \(3h\) of the origin. Otherwise the segment joining them stays at distance at least \(h\) from zero, where its derivative is \(O(h^{\alpha_c-1})\). Along a transverse ray through the origin the gradient difference is a fixed positive multiple of \(r^{\alpha_c}\). Thus the gradient has the critical Hölder exponent, and its quotient in \eqref{eq:little} stays bounded away from zero. The tangential eigenvalues computed above grow as \(r^{-2/k}\).

The averages also detect the singularity directly. In the real example let \(\xi_\perp\) be the projection of \(\xi\in\R^N\) onto the \(y\) variables. In the complex example take its projection onto the real coordinates of \(z'\). A change of variables at the origin gives, in either case,
\[
        \lim_{s\downarrow0}s^{-a}H_su(0)
           =\int_{\R^N}|\xi_\perp|^a\rho(\xi)\dd\xi>0 .
\]
Indeed, the remaining factor in each integrand is \(1+O(s^2)\) on \(B_1\). Thus a bounded critical quotient can occur at a singular point even for a smooth positive density.

\paragraph{The complex quadratic equation.}
When \(k=2\), the complex example reduces to \(u=(1+|z_1|^2)|z_2|\), independent of the remaining coordinates. Its regularized densities are locally bounded and converge to \(1/4\) where \(z_2\ne0\). Thus \(\mu_2[u]=\tfrac14\dd x\) everywhere. On the real line \(z_1=0\), \(z_2=t\), \(w=0\), the restriction is \(|t|\). This solution is locally Lipschitz and fails to be differentiable at the origin. For \(C^1\) solutions, \eqref{eq:little} holds on each relatively compact ball, so Corollary~\ref{cor:little} applies.

\subsection{Little Hölder and Dini conditions on the gradient}

\begin{proof}[Proof of Corollary~\ref{cor:little}]
Choose concentric balls \(K\Subset K'\Subset\Omega\) and let \(\omega\) be the common gradient modulus on \(K'\). For \(x\in K\) and \(0<r<\dist(K,\partial K')\), we subtract the affine tangent at \(x\) in the radial average. Its linear part has integral zero. Hence \(0\le H_ru(x)\le r\omega(r)\), and
\[
 \sup_{(u,f)\in\mathcal U}E_K(u,r)\le\frac{\omega(r)}{r^{\,1-2/k}}\le\eta(r).
\]
Now \eqref{eq:little} gives \eqref{eq:interiorcriterion}, so we apply Theorem~\ref{thm:interior}. When \(k=2\), the power \(1-2/k\) is zero and the gradient of a single \(C^1\) solution is uniformly continuous on \(\overline K\).
\end{proof}

\begin{proof}[Proof of Corollary~\ref{cor:dini}]
Let \(\omega\) be the common gradient modulus on an interior ball. Since \(\omega\) is nondecreasing, for \(0<s<1/8\) we have
\[
    \left(\frac{\omega(s)}{s^{\alpha_c}}\right)^p
           \le 2^p\int_s^{2s}\left(\frac{\omega(t)}{t}\right)^p\dd t .
\]
Indeed, \(\omega(t)\ge\omega(s)\) on \([s,2s]\) and \((1-\alpha_c)p=1\). Taking the supremum over \(0<s\le r<1/8\), we obtain \(\eta(r)^p\le 2^p\int_0^{2r}(\omega(t)/t)^p\dd t\). This tends to zero by \eqref{eq:dini}, so Corollary~\ref{cor:little} gives the estimates.
\end{proof}

For the logarithmic moduli in \eqref{eq:log} the critical quotient is \(M(\log(e/t))^{-\gamma}\), so \eqref{eq:little} holds for every \(\gamma>0\). The integrand in \eqref{eq:dini} is \(M^p/[t(\log(e/t))^{p\gamma}]\). The change of variables \(s=\log(e/t)\) shows that the integral converges exactly when \(p\gamma>1\), or \(\gamma>2/k\). The slower modulus \(t^{\alpha_c}/\log\log(e^e/t)\) also satisfies \eqref{eq:little}.

We can also compare the gradient hypotheses directly. On a small ball let
\[
           v(x)=|x|^a/\log(e/|x|)\quad(x\ne0),\qquad v(0)=0.
\]
For \(r=|x|\) small, \(|Dv(x)|\le Cr^{a-1}/\log(e/r)\) and \(|D^2v(x)|\le Cr^{-\kappa}/\log(e/r)\). If \(|x-y|=h\) and either point belongs to \(B_{2h}\), the first estimate bounds \(|Dv(x)-Dv(y)|\) by \(Ch^{\alpha_c}/\log(e/h)\). Otherwise the segment stays outside \(B_h\). The second estimate gives the same bound, since \(r^{-\kappa}/\log(e/r)\) decreases with \(r\) near zero. Thus \(v\) satisfies \eqref{eq:little}, whereas its radial derivative at distance \(h\) has order \(h^{\alpha_c}/\log(e/h)\). It follows that \(Dv\) has no Hölder exponent greater than \(\alpha_c\) near zero. This calculation compares the a priori hypotheses on functions.

\end{document}